\documentclass[11pt]{article}
\usepackage[letterpaper,margin=1in]{geometry}
\usepackage{amsmath,amssymb,amsthm}
\usepackage{mathrsfs}
\usepackage{enumitem}
\usepackage{xcolor}
\definecolor{linkblue}{rgb}{0,0,0.5}
\usepackage[numbers,sort&compress]{natbib}
\usepackage[colorlinks=true,linkcolor=linkblue,urlcolor=linkblue,citecolor=red]{hyperref}
\hypersetup{pdftitle={Non-Existence of Strong Solutions to the 2D Stochastic Navier-Stokes Equations with No-Slip Boundary},pdfauthor={Daniel Goodair}}

\theoremstyle{plain}
\newtheorem{theorem}{Theorem}[section]
\newtheorem{lemma}[theorem]{Lemma}
\newtheorem{proposition}[theorem]{Proposition}

\theoremstyle{definition}
\newtheorem{definition}[theorem]{Definition}
\newtheorem{assumption}[theorem]{Assumption}

\theoremstyle{remark}
\newtheorem{remark}[theorem]{Remark}
\numberwithin{equation}{section}

\newcommand{\bl}{\par\vspace{\baselineskip}}

\newcommand{\dom}{\mathscr{O}}
\newcommand{\bd}{\partial\mathscr{O}}
\newcommand{\Pp}{\mathcal{P}}
\newcommand{\G}{\mathcal{G}}
\newcommand{\Lsig}{L^2_\sigma}
\newcommand{\Wsig}{W^{1,2}_\sigma}
\newcommand{\Wtwo}{W^{2,2}_\sigma}
\newcommand{\Wbar}{\bar{W}^{1,2}_\sigma}
\newcommand{\R}{\mathbb{R}}

\newcommand{\PP}{\mathbb{P}}
\newcommand{\F}{\mathcal{F}}
\newcommand{\dd}{\mathrm{d}}

\newcommand{\inner}[2]{\left\langle #1,#2\right\rangle}
\newcommand{\norm}[1]{\left\Vert #1\right\Vert}
\newcommand{\nn}{\underline{n}}
\newcommand{\tg}{\underline{\iota}}
\newcommand{\one}{\mathbf{1}}
\newcommand{\Div}{\operatorname{div}}
\newcommand{\curl}{\operatorname{curl}}

\newcommand{\tr}{\operatorname{tr}}
\newcommand{\T}{\top}
\newcommand{\Mo}{M^{\circ}}

\title{Non-Existence of Strong Solutions to the 2D Stochastic Navier--Stokes Equations with No-Slip Boundary}
\author{Daniel Goodair\footnote{EPFL, \texttt{daniel.goodair@epfl.ch}}}
\date{}

\begin{document}

\maketitle

\begin{abstract}
We prove that the two-dimensional stochastic Navier--Stokes equations with Stratonovich transport noise and no-slip boundary condition do not, in general, admit analytically strong solutions. For every non-zero noise coefficient $\xi\in W^{2,\infty}$ which is divergence-free and zero on the boundary, there exist smooth, compactly supported, divergence-free initial conditions from which no local strong solution can exist. Such initial conditions are dense in the subspace of $W^{1,2}$ consisting of divergence-free functions that are zero on the boundary. The result is shown for both transport and transport--stretching noise, as well as the simple case of multiplication by any non-constant scalar field. This appears to be the first result in which a smooth transport noise whose coefficient respects the boundary condition destroys some well-posedness of the deterministic problem, and it does so for every such noise.
\end{abstract}

\tableofcontents

\section{Introduction}

We study the two-dimensional incompressible stochastic Navier--Stokes equations
\begin{equation}\label{eq:SNS}
u_t = u_0 - \int_0^t (u_s\cdot\nabla)u_s\,\dd s + \nu\int_0^t \Delta u_s\,\dd s - \int_0^t \G u_s\circ\dd W_s - \nabla\rho_t
\end{equation}
on a smooth, bounded and simply connected domain $\dom\subset\R^2$, supplemented with the divergence-free and no-slip boundary conditions
\begin{equation}\label{eq:noslip}
\Div u = 0 \ \text{ in } \dom,\qquad u = 0 \ \text{ on } \bd .
\end{equation}
Here $u$ is the velocity of the fluid, $\rho$ the pressure, $\nu>0$ the viscosity, $W$ a standard real valued Brownian Motion and $\G$ a linear operator, with the stochastic integral understood in the Stratonovich sense. Our main result is given for transport type noise,
\begin{equation}\label{eq:noises}
\G u = (\xi\cdot\nabla)u\qquad\text{or}\qquad \G u = (\xi\cdot\nabla)u + (\nabla\xi)^{\T}u,
\end{equation}
where the spatial correlation function $\xi:\dom\to\R^2$ is divergence-free and zero on $\bd$, and $\big((\nabla\xi)^{\T}u\big)^j=\sum_{k}u^k\partial_j\xi^k$. The first operator in \eqref{eq:noises} gives a pure transport noise, whilst the second is a transport--stretching noise corresponding to Holm's \textit{Stochastic Advection by Lie Transport} \cite{Holm15}. Whilst such noise is the focus of this article, we shall present some results much more generally and give further attention to the case of multiplication by a matrix field.
\bl
Noise of the form \eqref{eq:noises} has defined significant bodies of work in the stochastic fluids community over the last decade and more. It describes the transport of the fluid by unresolved scales, and is derived from stochastic variational principles \cite{Holm15}, from stochastic Lagrangian descriptions of a turbulent flow \cite{Mem14,MR04}, and by stochastic model reduction in multi-scale systems \cite{DP24,FP22}. Transport type noise has also been applied in numerical modelling and data assimilation \cite{CCHMR24,CCHPS20,CHK23,DMC22,ECLG23}. Analytically, the popularity of such noise is owed in no small part to its preservation of the well-posedness properties of deterministic equations \cite{BCF92,CFH19,GooSAA,Goo24nodea,LC23}, even enhancing these properties in well-chosen cases \cite{CM26, FGP10,FGL21delayed,FL21,Gal20,GL25}. Our work strikes a deep contrast with these developments: we show that when one introduces noise of the form \eqref{eq:noises} to the classically well-posed 2D Navier--Stokes equations with no-slip boundary condition, the existence of analytically strong solutions is irreparably lost.

\subsection{Main Result}\label{subs:mainresults}

We begin with a first statement of our main result, later followed by a more complete version in Theorem \ref{thm:transport}. Notations and definitions will be properly established in Section \ref{sec:prelim}, although we briefly introduce some here: $\Lsig$ and $\Wsig$ are the closures in $L^2(\dom;\R^2)$ and $W^{1,2}(\dom;\R^2)$ of the smooth, compactly supported, divergence-free functions denoted $C^{\infty}_{0,\sigma}$, so that $\Wsig$ consists of all $f\in W^{1,2}(\dom;\R^2)$ which are divergence-free and zero on $\bd$. We further define $\Wtwo:=W^{2,2}(\dom;\R^2)\cap\Wsig$ and $\Pp$ as the Leray Projector, that is the orthogonal projection of $L^2(\dom;\R^2)$ onto $\Lsig$. For functions on $\dom$ with values in $\R^2$ we omit the domain and the target from here on, writing for instance $L^2$ and $W^{1,2}$ for $L^2(\dom;\R^2)$ and $W^{1,2}(\dom;\R^2)$. The equation \eqref{eq:SNS} is understood after projection by $\Pp$ and in its It\^{o} form, see \eqref{eq:ito}. A \emph{local strong solution} is a pair $(u,\tau)$, where $\tau$ is a $\PP$-a.s.\ positive stopping time and $u \in L^\infty([0,\tau];W^{1,2}_{\sigma}) \cap L^2([0,\tau];W^{2,2}_{\sigma})$ satisfies the equation in $\Lsig$ up to the time $\tau$, see Definition \ref{def:solution}. Then, our main result is the following.

\begin{theorem}\label{thm:intro-transport}
Let $\G$ be either of the operators in \eqref{eq:noises}. For all non-zero $\xi\in W^{2,\infty}(\dom;\R^2) \cap W^{1,2}_{\sigma}$, there exists an initial condition $u_0\in C^{\infty}_{0,\sigma}$ from which no local strong solution of \eqref{eq:SNS} exists. In fact, the collection of all such initial conditions forms a dense subset of $\Wsig$.
\end{theorem}

We emphasise that Theorem \ref{thm:intro-transport} is not a statement about the loss of regularity or the blow-up of solutions in finite time: \emph{no local solution exists}. It is also not a consequence of insufficient regularity of the data, or of their behaviour near the boundary: for every non-zero $\xi \in C^{\infty}_{0,\sigma}$, initial conditions $u_0 \in C^{\infty}_{0,\sigma}$ from which no local strong solution exists are found. Instead, the phenomenon owes to the pressure generated by the noise, $\nabla q=(I-\Pp)\G u$, which is determined by a Neumann problem on the whole of $\dom$ and transmits the noise to the boundary instantaneously. It is also worth stressing that existence and uniqueness of analytically weak solutions to this problem, that is $u \in L^\infty([0,T];L^2_{\sigma}) \cap L^2([0,T];W^{1,2}_{\sigma})$, has been established \cite{Goo24nodea,GC25spa}. Therefore, as a unique weak solution exists from each initial condition considered in Theorem \ref{thm:intro-transport}, one can phrase the problem as a question of regularity of this weak solution. In particular, the point is not that the boundary-transmitted noise gives the solution a non-zero boundary value: the weak solution belongs to $W^{1,2}_{\sigma}$, and hence is zero on $\partial \mathscr{O}$. Rather, the solution must be rough enough so that the boundary trace of the (time-integrated) drift carries a quadratic variation which can compensate that generated by the noise. Thus the weak solution must instantaneously lose the additional regularity of the initial condition.
\bl
Whilst we shall not exhaustively describe our results for general noise here, let us also mention the much more innocent looking case of multiplication by a non-constant scalar field: more precisely, $\mathcal{G}u = mu$ with $m \in W^{2,\infty}(\mathscr{O};\R)$ non-constant. The conclusion of Theorem \ref{thm:intro-transport} is unchanged for this noise, and the mechanism is exactly as described above, see Proposition \ref{prop:dichotomy}. In particular, the failure of the weak solution to achieve strong-class regularity owes in no way to the gradient dependency of the noise. Moreover, it is not the case that the no-slip boundary simply prevents the cancellation of noise-induced derivatives so satisfyingly observed on the torus; the issue described here runs far more deeply.
\bl
Our result is stated for a single Brownian driver only for simplicity; introducing further, independent noise into the system can never compensate the quadratic variation of the boundary trace intrinsic to the mechanism discussed above. Additional noise adds only further constraints on a solution and can only enlarge the collection of initial conditions from which no solution exists: see Remarks \ref{rem:manyBM} and  \ref{rem:3Dtransport}.
\bl
As a final comment before describing the key ideas of the proof, we point to the fact that strong solutions with transport--stretching noise have been shown to exist in the case of Navier slip boundary conditions \cite{Goo25jde}. There the tangential component of the velocity is not prescribed on $\bd$ but tied to the tangential stress. Resultantly only the condition $u \cdot \underline{n} = 0$ on $\partial \mathscr{O}$ is observed at the $W^{1,2}$ level, with which the projected noise is compatible. We revisit this discussion in Subsection \ref{subs:related}.

\subsection{The Idea of the Proof}\label{subs:idea}

We identify three key steps in the proof of Theorem \ref{thm:intro-transport}, explained below. Much of this paper's work is carried out in generality beyond the equation \eqref{eq:SNS}, reflected in the forthcoming descriptions. 

\subsubsection*{Necessary boundary condition on the noise}
Let us illustrate the idea with a formal observation. Suppose that $u$ is a solution of the equation, obtained after projection and passage to the It\^{o} form, giving
$$\dd u_t=\left[-\Pp\big((u_t\cdot\nabla)u_t\big)+\nu\Pp\Delta u_t+\frac12(\Pp\G)^2u_t\right]\dd t-\Pp\G u_t\,\dd W_t .$$
More generally, we consider
$$\dd u_t=F_t\,\dd t+G_t\,\dd W_t.$$
Let us evaluate this identity on the boundary. As the solution $u$ is zero on $\bd$, the right-hand side must vanish there as well. The drift is of finite variation and cannot compensate a martingale, so the martingale part must vanish on the boundary by itself: $G_t$ must be zero on $\bd$ for almost every time. The first step is to prove this necessary condition.
\bl
Whether or not such a formal argument can be made rigorous is a question of regularity. Indeed we have already discussed the existence of weak solutions despite a non-zero boundary value of the projected noise, as the (time-integrated) drift is sufficiently rough for its boundary trace to carry a quadratic variation. Under $L^2([0,T];W^{3,2})$ regularity of solutions, the drift belongs to $L^2([0,T];W^{1,2})$ so one can take the boundary trace and the above heuristic can be argued rigorously; this is the content of Flandoli's work \cite{Fla90}, which we revisit in Subsection \ref{subs:related}.

\bl
For strong solutions the equation cannot be restricted to the boundary term by term, as the drift belongs only to $L^2([0,T];L^2)$. On the surface such solutions sit in an intermediary regime, between the weak solutions where the noise need not be zero on the boundary, and more regular solutions where it must be. A priori it is not clear to what camp they belong. It is in fact the latter, as we argue here. Extending the formal argument to this setting requires two key ideas. The first is to consider the boundary trace of the time-integrated drift as a whole, rather than the integrand term by term. The second is not to show that this quantity is of finite variation, but simply that it has null quadratic variation interpretable in the generalised sense of Russo-Vallois (Lemma \ref{lem:qv}). To this end, observe that the stochastic integral $\mathcal{M}_t:=\int_0^tG_s\,\dd W_s$ is constructed in $W^{1,2}$ so its trace is a continuous local martingale. Let
$$Y_t:=u_t-\mathcal{M}_t=u_0+\int_0^tF_s\,\dd s .$$
As $u_t$ is zero on $\bd$, the first expression shows that $Y_t$ belongs to $W^{1,2}$ and has a trace, even though $F_t$ does not, and that $Y_t=-\mathcal{M}_t$ on $\bd$. Using the trace inequality $\norm{f}_{L^2(\bd)}^2\leq c\norm{f}_{L^2(\dom)}\norm{f}_{W^{1,2}(\dom)}$, we deduce that
\begin{equation}\label{eq:idea-intro}
\frac1\delta\int_0^T\norm{Y_{t+\delta}-Y_t}_{L^2(\bd)}^2\dd t\leq c\left(\int_0^{T+\delta}\norm{F_s}^2\dd s\right)^{1/2}\left(\int_0^T\norm{Y_{t+\delta}-Y_t}_{W^{1,2}}^2\dd t\right)^{1/2},
\end{equation}
which approaches zero with $\delta$. As $Y$ agrees with $-\mathcal{M}$ on the boundary we may substitute $\mathcal{M}$ into the left-hand side, implying that the trace of $\mathcal{M}$ has zero quadratic variation (Lemma \ref{lem:qv}) and is therefore null. Thus $G_t$ must be zero on $\partial \mathscr{O}$ for almost every time. This is the content of Proposition \ref{prop:key}.

\subsubsection*{Compatibility requirement on the initial condition}
The previous part enforces that on the lifetime of a solution, the noise $\Pp\G u_s$ is zero on $\bd$ for almost every $s$. This quantity makes sense, as the solution $u_s$ belongs to $W^{2,2}_{\sigma}$ at almost every time hence $\mathcal{P}\mathcal{G}u_s \in W^{1,2}$. It is clear then that the solution must live, at almost every time, in a space on which $\mathcal{P}\mathcal{G}$ maps to zero trace functions. The goal now is to pass this compatibility requirement onto the initial condition, although for general $u_0 \in W^{1,2}_{\sigma}$ we only have that $\mathcal{P}\mathcal{G}u_0 \in L^2_{\sigma}$, leaving the boundary trace undefined.

\bl The main idea of this step is that we can decompose the noise into two parts $\G=\G_0+\G_1$: a first order operator $\G_1$ that respects the boundary condition even after Leray Projection, and a bounded operator $\G_0$ which, upon projection, may not, even though $\G_0u_s$ itself is zero on $\partial\mathscr{O}$. This decomposition for the noises \eqref{eq:noises} follows from \eqref{eq:decomp-intro} below, but for now let us discuss the proof for an abstract $\mathcal{G}$. For $\phi\in\Wtwo$, $\mathcal{P}\G_1\phi \in W^{1,2}_{\sigma}$ and in particular the well-defined trace of $\mathcal{P}\G\phi = \mathcal{P}\G_0\phi + \mathcal{P}\G_1\phi$ is simply the trace of $\mathcal{P}\G_0\phi$. Therefore, the requirement that $\Pp\G u_s$ is zero on $\bd$ for almost every $s$ is equivalent to the null trace of $\Pp\G_0 u_s$ for almost every $s$; that is, such $u_s$ must belong to 
$$K:=\left\{\phi\in\Wsig:\ \Pp\G_0\phi\in\Wsig\right\}.$$
 This space is the kernel of a bounded linear operator from $\Wsig$ into $L^2(\bd;\R^2)$, which sends $\phi$ to the trace of $\Pp\G_0\phi$, so it is a closed linear subspace of $\Wsig$ and in particular it is weakly closed. Leveraging the regularity $u \in C([0,\tau];L^2_{\sigma}) \cap L^\infty([0,\tau];W^{1,2}_{\sigma})$, we can find suitable times $s_n\to0$ for which each $u_{s_n} \in K$ and the sequence $(u_{s_n})$ is bounded in $W^{1,2}_{\sigma}$. Thus $u_0$ is a weak limit in $W^{1,2}_{\sigma}$ of elements of the weakly closed subspace $K$, enforcing that $u_0 \in K$. In particular if $u_0 \notin K$ then no local strong solution exists. This is the content of Theorem \ref{thm:general}. 

\bl
The part $\G_1$ does not enter this condition, and indeed the condition is independent of the choice of decomposition into $\G_0$ and $\G_1$. As motivated, any more regular $\phi \in W^{2,2}_{\sigma}$ belongs to $K$ if and only if $\Pp\G\phi \in W^{1,2}_{\sigma}$, which would be true for any alternative decomposition into $\tilde{\mathcal{G}}_0 + \tilde{\mathcal{G}}_1$. In this case $\tilde{K}$ would be defined as the kernel of a bounded operator which agrees with the one defining $K$ on the dense subspace $W^{2,2}_{\sigma}$ of $W^{1,2}_{\sigma}$, hence everywhere by continuity, thus agreeing with $K$.

\bl
The fact that the noises \eqref{eq:noises} admit such a decomposition follows from the identities
\begin{equation}\label{eq:decomp-intro}
\begin{aligned}
(\xi\cdot\nabla)u&=[\xi,u]+(\nabla\xi)u,\\
(\xi\cdot\nabla)u+(\nabla\xi)^{\T}u&=[\xi,u]+2(D\xi)u,
\end{aligned}
\end{equation}
where $[\xi,u]:=(\xi\cdot\nabla)u-(u\cdot\nabla)\xi$ is the Lie bracket of the vector fields $\xi$ and $u$, and $D\xi:=\frac12\left(\nabla\xi+(\nabla\xi)^{\T}\right)$ is the \emph{deformation tensor} of $\xi$. The Lie bracket is familiar in the study of transport--stretching noise: in three dimensions the curl of this noise applied to a field $A$ is $[\xi,\curl A]$, which is the form the noise takes at the level of the vorticity. The Lie bracket of $\xi$ with a curl is thus again a curl, and in particular divergence-free. In two dimensions the same is seen from $[\xi,\nabla^{\perp}\psi]=\nabla^{\perp}(\xi\cdot\nabla\psi)$, or by the direct computation in Lemma \ref{lem:structure}. Moreover the Lie bracket is zero on $\partial \mathscr{O}$, owing to that of $u$ and $\xi$, so it is invariant under the Leray Projection and fits the bill of $\mathcal{G}_1$. The remaining parts of the noise are bounded operators, and the space $K$ is
\begin{equation}\label{eq:K-xi-intro}
K:=\begin{cases}
\left\{\phi\in\Wsig:\ \Pp\big((\nabla\xi)\phi\big)\in\Wsig\right\} & \text{if }\ \G=(\xi\cdot\nabla),\\[3pt]
\left\{\phi\in\Wsig:\ \Pp\big((D\xi)\phi\big)\in\Wsig\right\} & \text{if }\ \G=(\xi\cdot\nabla)+(\nabla\xi)^{\T}.
\end{cases}
\end{equation}

\subsubsection*{Construction of incompatible initial conditions}
The problem now boils down to constructing an element of $W^{1,2}_{\sigma}$ which does not belong to $K$; in fact, as in Theorem \ref{thm:intro-transport}, an element in $C^{\infty}_{0,\sigma}$ is constructed. Notice that both cases of $K$ in \eqref{eq:K-xi-intro} are of the form
$$K_M:=\left\{\phi\in\Wsig:\ \Pp(M\phi)\in\Wsig\right\}$$
for some matrix field $M \in W^{1,\infty}(\mathscr{O}; \R^{2 \times 2})$. We develop our construction for general matrices. Every matrix is the sum of a multiple of the identity, a multiple of the rotation by a right angle $J\phi:=(-\phi^2,\phi^1)$, and its \emph{trace-free symmetric part} $\Mo$:
$$M=aI+bJ+\Mo,\qquad\Mo:=\frac12\left(M+M^{\T}\right)-\frac12\tr(M)I .$$
This decomposition is classical: $aI$ is the trace part of $M$, $bJ$ is its antisymmetric part and $\Mo$ is what remains of its symmetric part. For the gradient of a velocity field the three parts are the rates of expansion, of rotation and of shear; these are the quantities of $\xi$ appearing in the decomposition for $M = \nabla \xi$ as in the case of $\mathcal{G} = (\xi \cdot \nabla)$. Our analysis centres around $\Mo$, which we motivate now. Let $\phi\in\Wsig$, and consider its stream function representation $\phi=\nabla^{\perp}\psi:=(-\partial_2\psi,\partial_1\psi)$ for a $\psi$ which is zero on $\bd$. Then, as $J\nabla^{\perp}\psi=-\nabla\psi$, the first two terms of $M$ acted on $\phi$ produce
$$a\phi=\nabla^{\perp}(a\psi)-\psi\,\nabla^{\perp}a,\qquad bJ\phi=-b\nabla\psi=-\nabla(b\psi)+\psi\,\nabla b .$$
Of course, it is the Leray Projection of these quantities which are relevant for determining $K_M$. As $a \psi$ is again a valid stream function, $\nabla^{\perp}(a\psi) \in L^2_{\sigma}$ is invariant under the Leray Projection; as it is zero on $\bd$, this term does not contribute to the boundary value. In $bJ\phi$, the term $- \nabla (b\psi)$ vanishes under Leray Projection entirely. Therefore, the only remaining terms with potentially non-trivial boundary contribution from $aI$ and $bJ$ have lost the derivative in $\psi$. Where $\Mo$ is non-zero it carries the part of highest order, in terms of the stream function, of $\Pp(M\phi)$ at the boundary. Choosing $\psi$ to be a non-negative bump function concentrated near such a point, the boundary value of $\Pp(\Mo\phi)$ cannot be compensated by the lower order terms. Our plan thus centres around the existence of a point $x_0$ such that $\Mo(x_0) \neq 0$.

\bl
Still, actually proving that such a construction leads to a non-trivial boundary value requires some work. The idea is to set up a test to exclude elements from $K_M$, which is local on the support of $\phi$ and hence allows us to exploit the above principle. We recall that $(I - \Pp)M\phi = \nabla q$ for some $q$, the pressure generated by the noise, and for $\phi \in W^{1,2}_{\sigma}$ then $M\phi$ is zero on the boundary so $\Pp (M \phi) = -\nabla q$ there. This is trivial if and only if $q$ is constant on the boundary, so the goal of our test will be to rule out this case. The ingredient to do so is the harmonic functions; observe that for a smooth harmonic function $h$, using the orthogonality of $L^2_{\sigma}$ with gradients and then Green's Identity,
$$\int_{\dom}M\phi\cdot\nabla h\,\dd x= \int_{\dom} \nabla q \cdot\nabla h\,\dd x = \int_{\bd}q\,\partial_{\nn}h\,\dd S.$$
 If $q$ is constant on the boundary, then by the Divergence Theorem 
$$\int_{\bd}q \, \partial_{\nn}h\,\dd S=q\int_{\bd}\partial_{\nn}h\,\dd S =q\int_{\dom}\Delta h\,\dd x=0,$$
so if $\phi \in K_M$ we must have that 
$$\int_{\dom}M\phi\cdot\nabla h\,\dd x= 0$$
for all smooth harmonic functions $h$. Therefore, the problem is reduced to constructing a $\phi \in W^{1,2}_{\sigma}$ and a harmonic $h$ for which this integral is non-zero. We return to the choice $\phi=\nabla^{\perp}\psi$ for a smooth, compactly supported function $\psi$. Integrating by parts in the second equality, with $\curl f:=\partial_1f^2-\partial_2f^1$, the integral becomes
\begin{equation}\label{intro eq}\int_{\dom}M\phi\cdot\nabla h\,\dd x=\int_{\dom}\phi\cdot M^{\T}\nabla h\,\dd x=-\int_{\dom}\psi\,\curl\left(M^{\T}\nabla h\right)\dd x .\end{equation}
Now we return to our previous heuristic, assuming the existence of a point $x_0$ such that $\Mo (x_0) \neq 0$, and choosing $\psi$ to be a non-negative bump function concentrated near $x_0$. We may choose $h$ such that $\nabla h (x_0) = 0$, so that all first order terms in $h$ are small on the narrow support of $\psi$. Moreover, the second order terms in $h$ of $\curl\left(M^{\T}\nabla h\right)$ are
$$(M_{12}+M_{21})\,\partial_1^2h+(M_{22}-M_{11})\,\partial_1\partial_2h,$$
in which only the two independent entries of $\Mo$ appear. The second derivatives $\partial_1^2h$ and $\partial_1\partial_2h$ of a quadratic harmonic polynomial are arbitrary constants, and choosing them equal to the two coefficients evaluated at $x_0$ gives that this is, at $x_0$,
$$(M_{12}(x_0)+M_{21}(x_0))^2+(M_{22}(x_0)-M_{11}(x_0))^2=2|\Mo(x_0)|^2.$$
As $M$ is Lipschitz, then this quantity again remains close to $2|\Mo (x_0)|^2$ on the support of $\psi$. Therefore, its sign will not change and the integral \eqref{intro eq} will be non-zero; $\phi = \nabla^{\perp} \psi$ is thus an element of $C^{\infty}_{0,\sigma}$ which is outside of $K_M$. Moreover, as $K_M$ is a closed proper subspace of $W^{1,2}_{\sigma}$ its complement $W^{1,2}_{\sigma} \setminus K_M$ is open and dense, so meets the fellow dense set $C^{\infty}_{0,\sigma}$ in a dense set. This is the content of Lemma \ref{lem:pressure} and Proposition \ref{prop:Ksmall}. 

\bl
The condition $\Mo(x_0)\neq0$ is one on the coefficient at a single point, which can be verified without solving any elliptic problem and which is sufficient for $K_M$ to be a proper subspace. However, it does not characterise $K_M$: we also prove non-existence when $\mathcal{G}u = mu$ for any non-constant $m \in W^{2,\infty}(\mathscr{O};\R)$, even though it is the case $M = mI$ where $\Mo = 0$. This is done in Proposition \ref{prop:dichotomy}.

\bl
Let us return to the noises \eqref{eq:noises}, motivating this part's study of matrices through the choices of $\nabla \xi$ and $D\xi$ appearing in \eqref{eq:K-xi-intro}. Observing that both matrices are trace-free due to the divergence-free property of $\xi$, and the symmetric part of $\nabla \xi$ is precisely the already symmetric $D\xi$, then the trace-free symmetric part of both matrices is $D\xi$. We have that
$$|D\xi|^2=\frac12|\nabla\xi|^2+\frac12\sum_{j,k}\partial_k\xi^j\,\partial_j\xi^k$$
so using the divergence-free and zero-boundary properties of $\xi$, integrating reveals that
$$\norm{D\xi}^2_{L^2(\mathscr{O};\R^{2 \times 2})}=\frac{1}{2}\norm{\nabla\xi}^2_{L^2(\mathscr{O};\R^{2 \times 2})}.$$
As $\xi$ is non-zero but zero on the boundary, this quantity is non-zero and the regime described above applies for both transport and transport--stretching noise. These are the key ideas behind Theorem \ref{thm:intro-transport}, with a more complete statement appearing as Theorem \ref{thm:transport}.

\subsection{Related Results}\label{subs:related}

\subsubsection*{Strong solutions without boundary}

On the torus, the existence and uniqueness of arbitrarily smooth solutions of \eqref{eq:SNS} with the noise \eqref{eq:noises} have been constructed across the works \cite{CFH19,GooSAA,LC23}. A theory in critical spaces is developed by Agresti and Veraar in \cite{AV24cmp}, and related results have been obtained on the whole space by Mikulevicius and Rozovskii in \cite{MR04,MR05}. The lack of regularity exposed in our work is due only to the boundary.

\subsubsection*{Navier boundary conditions}
The Navier boundary conditions read as
$$u\cdot\nn=0, \qquad 2(Du)\nn\cdot\tg+\alpha u\cdot\tg=0$$
on $\bd$, where $\tg$ is the unit tangent and $\alpha$ a friction coefficient which is itself a function of the boundary. Here $Du:=\frac12\left(\nabla u+(\nabla u)^{\T}\right)$ is the deformation tensor of $u$, the same object appearing in \eqref{eq:decomp-intro}. Under such conditions, the fluid still does not penetrate the boundary but does now slip along it relative to boundary friction and viscous stress. These conditions were proposed by Navier \cite{Nav1823}, derived by Maxwell from the kinetic theory of gases \cite{Max1879}, and obtained as a hydrodynamic limit of the Boltzmann equation in \cite{MSR03}. They also arise as effective boundary conditions, or wall laws, for flows which are not resolved up to the wall. For a rough wall on which the fluid satisfies the no-slip condition, a smooth boundary model of the interior flow has been shown to be more effective with Navier boundary conditions than the no-slip condition \cite{APV98,JM01,BGV08,GVM10}. In the large eddy simulation of turbulent flows, conditions of this type are imposed on the large scales of motion, which slip along the wall even though the fluid itself is stationary there \cite{GL00}. This is the level of description at which transport noise is introduced, as a model of the unresolved scales.
\bl
Navier boundary conditions have been studied extensively for the deterministic equations, in particular for the inviscid limit \cite{CMR98,LNP05,Kel06,AcevedoTapia}, and for stochastic equations in \cite{CT15,TC24}. For the transport--stretching noise, the existence and uniqueness of strong solutions under Navier boundary conditions, together with the inviscid limit, was proven in \cite{Goo25jde}. Higher order regularity was shown in \cite{Goo26na} and convergence to the weak solution of the no-slip problem, as $\alpha\to\infty$, was also established in \cite{Goo25friction}. The stark contrast in solution theory fundamentally owes to the following observation: the $W^{1,2}$ closure of smooth, divergence-free functions satisfying Navier boundary conditions is simply $W^{1,2} \cap L^2_{\sigma}$, a space in which the Leray Projected noise lives, whilst the same closure for the no-slip condition is $W^{1,2}_{\sigma}$. Obstructions to the well-posedness theory arising when the noise would not live in $W^{1,2}_{\sigma}$ were illustrated in \cite[Appendix D]{Goo26na}, see also the conclusion of \cite{Goo25jde}. Our results show that this is not a technical convenience, and furthermore construct the proper closed subspace $K$ of $W^{1,2}_{\sigma}$ outside of which this is realised. We hope that the discussion here can provide further motivation for the study of Navier boundary conditions in stochastic fluid dynamics.

\subsubsection*{Other results with the no-slip condition}
The existence of analytically weak solutions of the stochastic Navier--Stokes equations under the no-slip boundary condition were established in \cite{GC25spa,Goo24nodea} for the noises \eqref{eq:noises}, see also \cite{AV24cmp,BCF92,BT73,DHM23,FG95} for classical existence results and related noise structures. Strong solutions with the no-slip condition are available for noise which respects the boundary condition under Leray Projection, as established by Glatt-Holtz and Ziane \cite{GHZ09} and developed further in \cite{KV14,BP24}. That the strong setting is problematic for the no-slip condition has been recognised: it has been posed by the author as an open problem in \cite{Goo25jde,Goo25friction}, and Agresti and Veraar note in \cite[Remark 5.6]{AV24ptrf} that the noise would have to respect the boundary conditions after Leray Projection to apply their framework, which would lead to `strange assumptions'. Our work shows that for general noise an assumption of the form \cite{GHZ09} is necessary, and for a transport noise no amount of strange assumptions can save the solution theory in general.

\subsubsection*{Dirichlet problems for SPDEs}

As discussed in Subsection \ref{subs:idea}, the necessity of the noise to adhere to the boundary condition in Dirichlet problems for scalar parabolic equations was exposed in Flandoli's work \cite{Fla90}, where the solution must belong to $L^2([0,T];W^{3,2})$. Whilst the critical threshold of $L^2([0,T];W^{\frac{3}{2},2})$ is identified in \cite[Remark 3.1]{Fla90}, no proof is given and to the best of our knowledge such a result has not since been developed. Therefore our treatment of the case $L^2([0,T];W^{2,2})$, implicit in Proposition \ref{prop:key}, appears new, and the ideas required to extend down to this regularity are given in Subsection \ref{subs:idea}.

\bl
In a model case the necessity at this regularity was shown by Krylov \cite[Example 1.2]{Kry94}, for the heat equation on the half-line with additive noise. The solution and the noise coefficient are continued to the whole line by odd reflection across the boundary point, and the resulting equation is solved explicitly with the Fourier transform. Proposition \ref{prop:key} requires neither a flat boundary nor a representation of the solution, as the domain enters its proof only through the trace inequality \eqref{eq:trace}. The drift and noise considered are similarly far more general, and no moment bounds are assumed. Contextualised by the loss of regularity illustrated by Krylov, let us also mention the development of a theory in weighted Sobolev spaces \cite{Kry94,KL99,Lot99,Kim04}.
\bl
The restriction on the initial condition also has a precedent in \cite{Fla90}, where for a noise coefficient of the form $Bu$ it is required that $Bu_0$ must be zero on the boundary. Theorem \ref{thm:general} is the counterpart of this relation for the Navier--Stokes equations, with $\Pp\G$ in place of $B$, but it requires a different argument. In \cite{Fla90} the passage to the initial time is immediate, as the solutions considered there are continuous in time with values in $W^{2,2}$, so that the trace of $Bu_t$ is continuous in time. Our strong solutions are merely bounded in $\Wsig$ and continuous in $\Lsig$, and as discussed for an initial condition in $\Wsig$ the function $\Pp\G u_0$ does not typically have a well-defined trace. It is for this reason that the noise is decomposed in Theorem \ref{thm:general}, and we must also use a finer weak convergence argument to pass the requirement onto the initial condition.
\bl
Beyond these differences in regularity is the nature of the compatibility due to the pressure. In Flandoli's work the compatibility relations are local; if $B=b\cdot\nabla$ and $u$ is zero on the boundary, then $Bu$ is zero on the boundary as soon as $b$ is tangent to it. The noises \eqref{eq:noises} are compatible in this sense. It is the Leray Projector which destroys the compatibility, turning it into a non-local condition on the solution itself which fails for a dense set of initial conditions, whatever the non-trivial choice of $\xi$.

\subsubsection*{Compatibility conditions for the deterministic equations}
A non-local compatibility condition involving the pressure at the boundary is familiar from the deterministic Navier--Stokes equations. Heywood and Rannacher \cite{HR82} and Temam \cite{Tem82} showed that solutions are smooth up to the initial time only if the initial condition satisfies an overdetermined Neumann problem for the initial pressure, a condition described in \cite{HR82} as `virtually uncheckable'. Our condition $u\in K$ is an analogue, with the pressure generated by the noise in place of the initial pressure. In the deterministic problem the compatibility condition is needed only at the initial time and only for regularity above $W^{2,2}$ on $[0,T]$; higher regularity on $(0,T]$ holds regardless by parabolic smoothing. In the stochastic problem the noise acts at every time and is only of order one half in time, so the condition is required at almost every time and already at the level of strong solutions.

\subsubsection*{Drift which is non-zero on the boundary}
It should be remarked that and why the solution theory is not broken in the same way through an additional drift, even one which is non-trivial on the boundary after Leray Projection. Indeed, consider the deterministic problem supplemented with a forcing $\int_0^tf_s\,\dd s$ for any $f\in L^2([0,T];L^2)$. The equation admits a unique strong solution for every $u_0\in\Wsig$, see \cite[Chapter III]{Tem01}. At this regularity the boundary value of the drift is not seen and need not even be defined. If $f$ is smooth on $[0,T]\times\overline{\dom}$ then so is the solution at positive times, by parabolic smoothing \cite{HR82}. As $u_t$ is zero on $\bd$ at every time then so is its time derivative: the total drift after Leray Projection,
$$-\Pp\big((u_t\cdot\nabla)u_t\big)+\nu\Pp\Delta u_t+\Pp f_t,$$
is therefore zero on $\bd$ for all $t>0$. However, this is not a restriction on $f$. The boundary value of $\Pp\Delta u_t$ is not determined by the no-slip condition, and the smoothing immediately moves the solution into the set where the boundary value of $\Pp\Delta u_t$ cancels that of the remaining terms. For the noise there is no such mechanism: a martingale cannot be cancelled on the boundary by a drift, which is intrinsic to our approach. The only caveat to the described smoothness is up to and including the initial time, which is the content of the compatibility relations in \cite{HR82,Tem82} described above. 

\subsection{Organisation}

The paper is structured as follows. In Section \ref{sec:prelim} we collect some relevant preliminaries and define our strong solutions. Section \ref{sec:general} is devoted to general noise, and contains the three steps of the proof in their general form. Section \ref{sec:transport} treats the transport and transport--stretching noise, verifying the relevant conditions established in Section \ref{sec:general} and concluding with an extended version of Theorem \ref{thm:intro-transport}, Theorem \ref{thm:transport}.

\section{Preliminaries}\label{sec:prelim}

\subsection{Functional Analytic Preliminaries}\label{subs:functional}

Throughout the paper $\dom\subset\R^2$ is a bounded, simply connected domain with smooth boundary $\bd$ and outward unit normal $\nn$. For vector fields $f,g$ we write $(f\cdot\nabla)g:=\sum_{j}f^j\partial_jg$, and $\nabla g$ the Jacobian matrix $(\nabla g)_{jk}:=\partial_kg^j$ so that $(f\cdot\nabla)g=(\nabla g)f$. We use the Lebesgue and Sobolev spaces $L^p(\dom;\R^m)$ and $W^{k,p}(\dom;\R^m)$, and write $\norm{\cdot}$ and $\inner{\cdot}{\cdot}$ for the norm and inner product of $L^2(\dom;\R^m)$. The space $W^{1,2}_0(\dom;\R^m)$ is the closure of the smooth compactly supported functions in $W^{1,2}(\dom;\R^m)$, which is the kernel of the trace operator from $W^{1,2}(\dom;\R^m)$ into $L^2(\bd;\R^m)$; we say that $f\in W^{1,2}(\dom;\R^m)$ is zero on $\bd$ if it belongs to this space. We shall denote the trace operator by $\gamma$, which satisfies the multiplicative inequality
\begin{equation}\label{eq:trace}
\norm{\gamma f}_{L^2(\bd)}^2\leq c\norm{f}\norm{f}_{W^{1,2}}\qquad\text{for } f\in W^{1,2}(\dom;\R^m),
\end{equation}
see for instance \cite[(2.5)]{Kel06}. As $\dom$ is bounded with smooth boundary, $W^{1,\infty}(\dom;\R^m)$ is the space of Lipschitz functions on $\overline{\dom}$ with values in $\R^m$ \cite[Section 5.8.2, Theorem 4]{Eva10}. We shall use repeatedly that multiplication by a Lipschitz function preserves the property of being zero on $\bd$: if $M\in W^{1,\infty}(\dom;\R^{m\times m})$ and $f\in W^{1,2}_0(\dom;\R^m)$, then $Mf\in W^{1,2}_0(\dom;\R^m)$ and $\norm{Mf}_{W^{1,2}}\leq c\norm{M}_{W^{1,\infty}}\norm{f}_{W^{1,2}}$. For functions on $\dom$ with values in $\R^2$ we omit the domain and the target, writing $L^2$, $W^{k,2}$ and $W^{1,2}_0$ for $L^2(\dom;\R^2)$, $W^{k,2}(\dom;\R^2)$ and $W^{1,2}_0(\dom;\R^2)$; for scalar and matrix valued functions, and for functions on $\bd$, they are always written.
\bl
We recall the functional setting of the Navier--Stokes equations with the no-slip condition, referring to \cite[Chapter I]{Tem01}, \cite[Chapter 2]{RRS16} and \cite{CF88} for the proofs. Let $C^{\infty}_{0,\sigma}$ be the space of smooth, compactly supported, divergence-free functions from $\dom$ into $\R^2$, let $\Lsig$ and $\Wsig$ be its closures in $L^2$ and $W^{1,2}$ respectively, and set
$$\Wtwo:=W^{2,2}\cap\Wsig,\qquad \Wbar:=W^{1,2}\cap\Lsig .$$
Then $\Lsig$ consists of the $f\in L^2$ with $\Div f=0$ in $\dom$ and $f\cdot\nn=0$ on $\bd$, both understood in the weak sense, and
\begin{equation}\label{eq:Wsig}
\Wsig=\left\{f\in W^{1,2}_0:\ \Div f=0\right\}=\Wbar\cap W^{1,2}_0 .
\end{equation}
Thus an element of $\Wbar$ is divergence-free with zero normal component on $\bd$, and it belongs to $\Wsig$ if and only if it is zero on $\bd$. The Leray Projector $\Pp$ is the orthogonal projection of $L^2$ onto $\Lsig$. The orthogonal complement of $\Lsig$ is the space of gradients of functions in $W^{1,2}(\dom;\R)$, and $\Pp$ is bounded on $W^{1,2}$, see \cite[Chapter I, Remark 1.6]{Tem01}. Hence for every $f\in W^{1,2}$,
\begin{equation}\label{eq:helmholtz}
(I-\Pp)f=\nabla g\quad\text{with}\quad g\in W^{2,2}(\dom;\R),\qquad \norm{\nabla g}_{W^{1,2}}\leq c\norm{f}_{W^{1,2}} .
\end{equation}

For a scalar function $\psi$ we write $\nabla^{\perp}\psi:=(-\partial_2\psi,\partial_1\psi)$.  The field $\nabla^{\perp}\psi$ is divergence-free, and conversely, as $\dom$ is simply connected, every $\phi\in\Wsig$ is of the form $\phi=\nabla^{\perp}\psi$ for a stream function $\psi\in W^{2,2}(\dom;\R)\cap W^{1,2}_0(\dom;\R)$, see \cite[Chapter I, Section 3]{GR86}. We shall also make use of the curl and rotation in our analysis. For a vector field $f$ we set $\curl f:=\partial_1f^2-\partial_2f^1$, and introduce $J$ as the rotation by a right angle, $Jf:=(-f^2,f^1)$, so that $J\nabla\psi=\nabla^{\perp}\psi$ and $J\nabla^{\perp}\psi=-\nabla\psi$.
\bl
The Stokes Operator is $A:=-\Pp\Delta$ with domain $\Wtwo$, so that $\norm{Af}\leq c\norm{f}_{W^{2,2}}$ for $f\in\Wtwo$. The nonlinear term is $B(f,g):=\Pp\big((f\cdot\nabla)g\big)$, and by the inequality of Ladyzhenskaya there is a constant $c$ such that
\begin{equation}\label{eq:nonlinear}
\norm{B(f,f)}\leq c\norm{f}^{1/2}\norm{\nabla f}\norm{f}_{W^{2,2}}^{1/2}\qquad\text{for } f\in\Wtwo .
\end{equation}
Throughout, $c$ denotes a constant which may change from line to line.

\subsection{Probabilistic Preliminaries}\label{subs:probabilistic}

We fix a filtered probability space $(\Omega,\F,(\F_t)_{t\geq0},\PP)$ satisfying the usual conditions of completeness and right-continuity, supporting a standard real valued Brownian Motion $W$. Let $\mathcal{H}$ be a separable Hilbert space and $G:\Omega\times[0,\infty)\to\mathcal{H}$ a progressively measurable process with $\int_0^T\norm{G_s}_{\mathcal{H}}^2\dd s<\infty$ $\PP$-a.s.\ for every $T>0$. Then the It\^{o} integral $\int_0^tG_s\,\dd W_s$ is a continuous local martingale in $\mathcal{H}$, it satisfies $\inner{\int_0^tG_s\,\dd W_s}{\phi}_{\mathcal{H}}=\int_0^t\inner{G_s}{\phi}_{\mathcal{H}}\dd W_s$ for every $\phi\in\mathcal{H}$, and for a stopping time $\tau$ we have $\int_0^{t\wedge\tau}G_s\,\dd W_s=\int_0^t\one_{s\leq\tau}G_s\,\dd W_s$. We refer to \cite{GC24book,DPZ14,PR07} for this theory. In the present work we are only concerned with Stratonovich integrals through their It\^{o} equations; a rigorous conversion for unbounded operators is given in \cite{Goo25ito}.
\bl
We shall also use the following description of quadratic variation introduced by Russo and Vallois in \cite{RV95}. 

\begin{lemma}[{\cite[Corollary 5.1]{RV22}}]\label{lem:qv}
Let $m$ be a real valued continuous local martingale with quadratic variation $[m]$. Then for every $t\geq0$,
\begin{equation}\label{eq:qv}
\frac1\delta\int_0^t\left(m_{s+\delta}-m_s\right)^2\dd s\longrightarrow[m]_t\qquad\text{in probability as }\delta\downarrow0 .
\end{equation}
\end{lemma}

\begin{proof}
In \cite{RV22} the generalised bracket of a continuous process $X$ is defined as the limit in probability, as $\delta\downarrow0$, of
$$\frac1\delta\int_0^t\left(X_{s+\delta}-X_s\right)^2\dd s,$$
see Definitions 4.2 and 4.4 there. By \cite[Corollary 5.1]{RV22}, for the continuous local martingale $m$ it exists and is equal to the angle bracket of \cite[Definition 2.23]{RV22}, which is the quadratic variation $[m]$.
\end{proof}

\subsection{Notion of Solution}\label{subs:solution}

We now give a precise meaning to the equation \eqref{eq:SNS} for a general noise operator.

\begin{assumption}\label{ass:noise}
$\G$ is a linear operator which is bounded from $W^{1,2}$ into $L^2$ and from $\Wtwo$ into $W^{1,2}$: there is a constant $c$ such that
$$\norm{\G f}\leq c\norm{f}_{W^{1,2}}\ \text{ for } f\in W^{1,2},\qquad \norm{\G f}_{W^{1,2}}\leq c\norm{f}_{W^{2,2}}\ \text{ for } f\in\Wtwo .$$
\end{assumption}

Assumption \ref{ass:noise} is satisfied by all operators discussed in the introduction. Applying the Leray Projector to \eqref{eq:SNS} followed by the It\^{o}--Stratonovich conversion \cite{Goo25ito}, we arrive at the It\^{o} form
\begin{equation}\label{eq:ito}
u_t=u_0-\int_0^tB(u_s,u_s)\,\dd s-\nu\int_0^tAu_s\,\dd s+\frac12\int_0^t(\Pp\G)^2u_s\,\dd s-\int_0^t\Pp\G u_s\,\dd W_s,
\end{equation}
where $(\Pp\G)^2f:=\Pp\G(\Pp\G f)$. Under Assumption \ref{ass:noise}, for $f\in\Wtwo$ we have $\Pp\G f\in\Wbar$ and
\begin{equation}\label{eq:corrector}
\norm{\Pp\G f}\leq c\norm{f}_{W^{1,2}},\qquad\norm{\Pp\G f}_{W^{1,2}}\leq c\norm{f}_{W^{2,2}},\qquad \norm{(\Pp\G)^2f}\leq c\norm{f}_{W^{2,2}} .
\end{equation}
Every term of \eqref{eq:ito} is thus an element of $\Lsig$ when $u_s\in\Wtwo$. Moreover the noise coefficient $\Pp\G u_s$ then belongs to $W^{1,2}$, so that it has a trace on $\bd$; this is essential in Section \ref{sec:general}.

\begin{definition}\label{def:solution}
Let $u_0:\Omega\to\Wsig$ be $\F_0$-measurable and $\tau$ be a stopping time. A process $u$ is said to be a \emph{strong solution of the equation \eqref{eq:ito} up to $\tau$} if $u_{\cdot}\one_{\cdot\leq\tau}$ is progressively measurable in $\Wtwo$, $\PP$-a.s.\ for every $T>0$ we have
\begin{equation}\label{eq:regularity}
u_{\cdot\wedge\tau}\in L^{\infty}\left([0,T];\Wsig\right),\qquad u_{\cdot}\one_{\cdot\leq\tau}\in L^2\left([0,T];\Wtwo\right),
\end{equation}
and the identity
\begin{equation}\label{eq:itostopped}
u_{t\wedge\tau}=u_0-\int_0^{t\wedge\tau}B(u_s,u_s)\,\dd s-\nu\int_0^{t\wedge\tau}Au_s\,\dd s+\frac12\int_0^{t\wedge\tau}(\Pp\G)^2u_s\,\dd s-\int_0^{t\wedge\tau}\Pp\G u_s\,\dd W_s
\end{equation}
holds in $\Lsig$ for all $t\geq 0$. If in addition $\tau>0$ $\PP$-a.s., then the pair $(u,\tau)$ is said to be a \emph{local strong solution} of the equation \eqref{eq:ito}, or of the equation \eqref{eq:SNS}.
\end{definition}

\begin{remark}\label{rem:solution}
The integrals in \eqref{eq:itostopped} are well defined: by \eqref{eq:regularity}, \eqref{eq:nonlinear} and \eqref{eq:corrector},
\begin{align*}
\int_0^{T\wedge\tau}\norm{B(u_s,u_s)}^2\dd s&\leq c\sup_{s\leq T\wedge\tau}\norm{u_s}\sup_{s\leq T\wedge\tau}\norm{\nabla u_s}^2\int_0^{T\wedge\tau}\norm{u_s}_{W^{2,2}}\dd s<\infty,\\
\int_0^{T\wedge\tau}\left(\norm{(\Pp\G)^2u_s}^2+\norm{\Pp\G u_s}_{W^{1,2}}^2\right)\dd s&\leq c\int_0^{T\wedge\tau}\norm{u_s}_{W^{2,2}}^2\dd s<\infty,
\end{align*}
$\PP$-a.s.\ for every $T>0$, and $\norm{Au_s}\leq c\norm{u_s}_{W^{2,2}}$. The evolution equation \eqref{eq:itostopped} ensures that the stopped process $u_{\cdot\wedge\tau}$ is automatically adapted with $\PP$-a.s.\ continuous paths in $\Lsig$, and although most definitions would ask for continuity in $W^{1,2}_{\sigma}$, we have left this out for our non-existence result to be as general as possible. Similarly no moment bounds are required of the solution.  A strong solution up to $\tau$ carries no information on the event $\{\tau=0\}$, and our results are accordingly statements about the event $\{\tau>0\}$ or the lack of local strong solutions.
\end{remark}

\section{General Noise}\label{sec:general}

In this section we prove the main results under general settings. Subsection \ref{subs:key} establishes that on the lifetime of any solution, the Leray Projected noise must be zero on the boundary at almost every time. Subsection \ref{subs:generalthm} identifies the compatibility requirement on the initial condition for a general noise which decomposes into an unbounded part whose projection respects the boundary condition, and a bounded part whose projection may violate it. Subsection \ref{subs:orderzero} is concerned with the construction of an incompatible initial condition in the case of multiplication by a matrix field, of which the bounded parts of the noises \eqref{eq:noises} are a particular case.

\subsection{Necessary Boundary Condition on the Noise}\label{subs:key}

Our first result in this section is stated for an abstract equation.

\begin{proposition}\label{prop:key}
Let $\tau$ be a stopping time, $u$ be a process with values in $L^2$, and $F$ and $G$ be progressively measurable processes in $L^2$ and in $W^{1,2}$ respectively. Suppose that $\PP$-a.s., for every $T>0$,
\begin{equation}\label{eq:key-reg}
u_{\cdot\wedge\tau}\in L^2\left([0,T];W^{1,2}_0\right)\qquad\text{and}\qquad\int_0^{T\wedge\tau}\left(\norm{F_s}^2+\norm{G_s}_{W^{1,2}}^2\right)\dd s<\infty,
\end{equation}
and that the identity
\begin{equation}\label{eq:key-eq}
u_{t\wedge\tau}=u_0+\int_0^{t\wedge\tau}F_s\,\dd s+\int_0^{t\wedge\tau}G_s\,\dd W_s
\end{equation}
holds $\PP$-a.s.\ in $L^2$ for all $t\geq0$. Then $\PP$-a.s., $G_s$ is zero on $\bd$ for almost every $s\in[0,\tau]$.
\end{proposition}

\begin{proof}
Let $\tilde{F}_s:=F_s\one_{s\leq\tau}$ and $\tilde{G}_s:=G_s\one_{s\leq\tau}$, which are again progressively measurable. Conditions \eqref{eq:key-reg} and \eqref{eq:key-eq} state that $\PP$-a.s., for every $T>0$ and all $t\geq0$,
$$\int_0^{T}\left(\norm{\tilde{F}_s}^2+\norm{\tilde{G}_s}_{W^{1,2}}^2\right)\dd s<\infty\qquad\text{and}\qquad u_{t\wedge\tau}=u_0+\int_0^{t}\tilde{F}_s\,\dd s+\int_0^{t}\tilde{G}_s\,\dd W_s .$$
Let
$$\mathcal{M}_t:=\int_0^t\tilde{G}_s\,\dd W_s,\qquad Y_t:=u_{t\wedge\tau}-\mathcal{M}_t .$$
The stochastic integral $\mathcal{M}$ is a continuous local martingale in $W^{1,2}$. With Lemma \ref{lem:qv} in mind, observing that $Y_t=u_0+\int_0^t\tilde{F}_s\,\dd s$ and using the Cauchy--Schwarz inequality,
\begin{equation}\label{eq:Y-time}
\norm{Y_{t+\delta}-Y_t}\leq\delta^{1/2}\left(\int_t^{t+\delta}\norm{\tilde{F}_s}^2\dd s\right)^{1/2}\qquad \PP\text{-a.s.\ for all }t\geq0\text{ and }\delta>0.
\end{equation}
Furthermore $Y\in L^2([0,T];W^{1,2})$ for every $T>0$, by the regularity of $u$ and $\mathcal{M}$, and as $u_{t\wedge\tau}$ is zero on $\bd$ for almost every $t$,
\begin{equation}\label{eq:Y-trace}
\gamma Y_t=-\gamma \mathcal{M}_t\qquad\text{for almost every }t\geq0 .
\end{equation}
In particular,
$$\gamma\left(\mathcal{M}_{t+\delta}-\mathcal{M}_t\right)=-\gamma\left(Y_{t+\delta}-Y_t\right) $$
$\PP$-a.s.\ for almost every $t \geq 0$.
Applying the trace inequality \eqref{eq:trace} followed by \eqref{eq:Y-time},
\begin{align*}
\norm{\gamma\left(\mathcal{M}_{t+\delta}-\mathcal{M}_t\right)}_{L^2(\bd)}^2=\norm{\gamma\left(Y_{t+\delta}-Y_t\right)}_{L^2(\bd)}^2&\leq c\norm{Y_{t+\delta}-Y_t}\norm{Y_{t+\delta}-Y_t}_{W^{1,2}}\\
&\leq c\,\delta^{1/2}\left(\int_t^{t+\delta}\norm{\tilde{F}_s}^2\dd s\right)^{1/2}\norm{Y_{t+\delta}-Y_t}_{W^{1,2}} .
\end{align*}
For $T>0$ and $0<\delta\leq1$, integrating over $t\in[0,T]$, dividing by $\delta$ and applying Cauchy--Schwarz once more, we find that
\begin{align*}
\frac1\delta\int_0^T\norm{\gamma\left(\mathcal{M}_{t+\delta}-\mathcal{M}_t\right)}_{L^2(\bd)}^2\dd t&\leq\frac{c}{\delta^{1/2}}\int_0^T\left(\int_t^{t+\delta}\norm{\tilde{F}_s}^2\dd s\right)^{1/2}\norm{Y_{t+\delta}-Y_t}_{W^{1,2}}\dd t\\
&\leq\frac{c}{\delta^{1/2}}\left(\int_0^T\int_t^{t+\delta}\norm{\tilde{F}_s}^2\dd s\,\dd t\right)^{1/2}\left(\int_0^T\norm{Y_{t+\delta}-Y_t}_{W^{1,2}}^2\dd t\right)^{1/2} .
\end{align*}
We control the first factor as follows:
\begin{align*}
\int_0^T\int_t^{t+\delta}\norm{\tilde{F}_s}^2\dd s\,\dd t
&=\int_0^T\int_0^\infty\one_{\{t\leq s\leq t+\delta\}}\norm{\tilde{F}_s}^2\dd s\,\dd t\\
&=\int_0^\infty\norm{\tilde{F}_s}^2\left(\int_0^T\one_{\{t\leq s\leq t+\delta\}}\,\dd t\right)\dd s\\
&=\int_0^\infty\norm{\tilde{F}_s}^2\,\big|[0,T]\cap[s-\delta,s]\big|\,\dd s\\
&=\int_0^{T+\delta}\norm{\tilde{F}_s}^2\,\big|[0,T]\cap[s-\delta,s]\big|\,\dd s\\
&\leq\delta\int_0^{T+\delta}\norm{\tilde{F}_s}^2\dd s
\leq\delta\int_0^{T+1}\norm{\tilde{F}_s}^2\dd s .
\end{align*}
Substituting this back in then the powers of $\delta$ cancel and we obtain
\begin{equation}\label{eq:zero-energy}
\frac1\delta\int_0^T\norm{\gamma\left(\mathcal{M}_{t+\delta}-\mathcal{M}_t\right)}_{L^2(\bd)}^2\dd t\leq c\left(\int_0^{T+1}\norm{\tilde{F}_s}^2\dd s\right)^{1/2}\left(\int_0^T\norm{Y_{t+\delta}-Y_t}_{W^{1,2}}^2\dd t\right)^{1/2} .
\end{equation}
The first integral on the right-hand side is finite, and the second tends to zero as $\delta\downarrow0$; this can be observed by approximating $Y \in L^2([0,T+1];W^{1,2})$ with some $Z \in C([0,T+1];W^{1,2})$ and leveraging uniform continuity. Hence the left-hand side of \eqref{eq:zero-energy} tends to zero as $\delta\downarrow0$, $\PP$-a.s.

\bl
To apply Lemma \ref{lem:qv} explicitly, consider arbitrary $h\in L^2(\bd;\R^2)$. As $f\mapsto\inner{\gamma f}{h}_{L^2(\bd)}$ is a continuous linear functional on $W^{1,2}$,
$$m_t:=\inner{\gamma \mathcal{M}_t}{h}_{L^2(\bd)}=\int_0^t\inner{\gamma\tilde{G}_s}{h}_{L^2(\bd)}\,\dd W_s$$
is a real valued continuous local martingale, with quadratic variation $[m]_t=\int_0^t\inner{\gamma\tilde{G}_s}{h}_{L^2(\bd)}^2\,\dd s$. Since $(m_{t+\delta}-m_t)^2\leq\norm{h}_{L^2(\bd)}^2\norm{\gamma(\mathcal{M}_{t+\delta}-\mathcal{M}_t)}_{L^2(\bd)}^2$, we deduce that $\frac1\delta\int_0^T(m_{t+\delta}-m_t)^2\,\dd t$ tends to zero $\PP$-a.s. Invoking Lemma \ref{lem:qv} gives $[m]_T=0$, hence
$$ \int_0^T\inner{\gamma\tilde{G}_s}{h}_{L^2(\bd)}^2\,\dd s=0$$
$\PP$-a.s. As $h\in L^2(\bd;\R^2)$ was arbitrary we must have that $\gamma\tilde{G}_s=0$ $\PP$-a.s.\ for almost every $s\geq0$, that is, $\gamma G_s=0$ for almost every $s\in[0,\tau]$.
\end{proof}

\subsection{Compatibility Requirement on the Initial Condition}\label{subs:generalthm}

Having established the boundary condition on the noise, we now look to identify a compatibility condition on the solution and pass this to the initial condition. We return explicitly to the Navier--Stokes equations but for general noise operators $\G=\G_0+\G_1$ made of two parts, as described in Subsection \ref{subs:idea}.

\begin{theorem}\label{thm:general}
Let $\G=\G_0+\G_1$, where $\G_0$ is a linear operator which is bounded from $L^2$ into $L^2$ and $W^{1,2}_0$ into itself, and $\G_1$ is a linear operator which is bounded from $W^{1,2}$ into $L^2$ and from $\Wtwo$ into $\Wsig$. Let
\begin{equation}\label{eq:K}
K:=\left\{\phi\in\Wsig:\ \Pp\G_0\phi\in\Wsig\right\}.
\end{equation}
Then $K$ is a closed linear subspace of $\Wsig$ which does not depend on the choice of $\G_0$ and $\G_1$ with $\G=\G_0+\G_1$. Furthermore let $u_0:\Omega\to\Wsig$ be $\F_0$-measurable, and $u$ be a strong solution of the equation \eqref{eq:ito} up to a stopping time $\tau$. Then the following hold.
\begin{enumerate}[label=\textup{(\roman*)}]
\item\label{item:general1} $\PP$-a.s., $\Pp\G u_s$ is zero on $\bd$ for almost every $s\in[0,\tau]$, that is, $\Pp\G u_s\in\Wsig$.
\item\label{item:general2} $\PP$-a.s.\ on the event $\{\tau>0\}$, $u_t\in K$ for every finite $t\in[0,\tau]$. In particular,
$$\PP\left(\{\tau>0\}\cap\{u_0\notin K\}\right)=0 .$$
\item\label{item:general3} If $\PP(u_0\notin K)>0$ then there does not exist a local strong solution of the equation \eqref{eq:ito} with initial condition $u_0$.
\end{enumerate}
\end{theorem}

 Theorem \ref{thm:general} is a converse to the classical existence theory. Strong solutions of stochastic Navier--Stokes equations with the no-slip condition are constructed under the assumption that the noise maps $\Wsig$ into itself, see \cite{GHZ09} and the discussion in Subsection \ref{subs:related}. In that case the theorem is void: for $u_0\in\Wtwo$ we have $\Pp\G_0u_0=\Pp\G u_0-\G_1u_0\in\Wsig$, which extends to every $u_0\in\Wsig$ by continuity of $\mathcal{P}\mathcal{G}_0$. Therefore, $K=\Wsig$. The theorem shows that an assumption of this kind cannot be dispensed with. It is not enough for $\G_0$ to preserve the boundary condition; what matters is the projected operator $\Pp\G_0$, a non-local requirement. Let us also note that $\mathcal{G}_0$ is only assumed to preserve the zero trace property to illustrate exactly this point, and it is not required for the proof. An operator $\mathcal{G}$ as in the theorem satisfies Assumption \ref{ass:noise}.

\begin{proof}
We first establish the properties of $K$. Let $\phi\in\Wsig$. Then  $\Pp\G_0\phi$ belongs to $\Wbar=W^{1,2}\cap\Lsig$, and by \eqref{eq:Wsig},
$$\Pp\G_0\phi\in\Wsig\quad\text{if and only if}\quad\gamma\left(\Pp\G_0\phi\right)=0 ,$$
which is to say that $K$ is the kernel of the operator $\mathcal{T} := \gamma\,\Pp\,\G_0$ from $\Wsig$ into $L^2(\bd;\R^2)$. This operator is linear and bounded, as a composition of such operators $\G_0: W^{1,2}_{\sigma} \rightarrow W^{1,2}_0$, $\Pp: W^{1,2}_0 \rightarrow \bar{W}^{1,2}_{\sigma}$ and $\gamma: \bar{W}^{1,2}_{\sigma} \rightarrow L^2(\bd;\R^2)$. Therefore $K$ is a closed linear subspace of $\Wsig$, and in particular it is weakly closed. As for the independence of the decomposition, for $\phi\in\Wtwo$ we have $\G_1\phi\in\Wsig$, so that $\Pp\G\phi=\G_1\phi+\Pp\G_0\phi$ and $\mathcal{T}\phi$ is the trace of $\Pp\G\phi$. Thus $\mathcal{T}$ is determined by $\G$ alone on the dense subspace $\Wtwo$, so by continuity $\mathcal{T}$ and $K$ do not depend on the decomposition of $\G$. Moreover, an element $\phi$ of $\Wtwo$ belongs to $K$ if and only if $\Pp\G\phi\in\Wsig$.
\bl
The first conclusion \ref{item:general1} follows from Proposition \ref{prop:key} with
$$F_s:=\left(-B(u_s,u_s)-\nu Au_s+\frac12(\Pp\G)^2u_s\right)\one_{s\leq\tau},\qquad G_s:=-\Pp\G u_s\,\one_{s\leq\tau}.$$
 The identity \eqref{eq:key-eq} is \eqref{eq:itostopped}, and the regularity \eqref{eq:key-reg} was observed in Remark \ref{rem:solution}. Proposition \ref{prop:key} therefore shows that $\PP$-a.s., $\Pp\G u_s$ is zero on $\bd$ for almost every $s\in[0,\tau]$. At almost every such $s$ we have $u_s\in\Wtwo$, hence $\Pp\G u_s\in\Wbar$ so $\Pp\G u_s\in\Wsig$.
\bl
Towards \ref{item:general2}, $\PP$-a.s.\ on $\{\tau>0\}$, for almost every $s\in[0,\tau]$ we have $u_s\in\Wtwo$ and $\Pp\G u_s\in\Wsig$, and hence $u_s\in K$. Fixing any finite $t\in[0,\tau]$, let us choose a sequence of times $s_n\in[0,\tau]$ such that $s_n \rightarrow t$, $u_{s_n} \in K$ and the sequence $(u_{s_n})$ is bounded in $\Wsig$; such a choice is possible by the $L^\infty\left([0,\tau];W^{1,2}_{\sigma}\right)$ regularity of $u$. The sequence converges to $u_t$ in $\Lsig$ by pathwise continuity of the solution on $[0,\tau]$, hence it converges to $u_t$ weakly in $\Wsig$. As $K$ is weakly closed, $u_t\in K$, yielding \ref{item:general2}. Finally, for a local strong solution we must have that $\PP(\tau>0)=1$, so \ref{item:general2} forces $\PP(u_0\notin K)=0$ which is \ref{item:general3}.
\end{proof}

\begin{remark}\label{rem:variants}
Just as Proposition \ref{prop:key} cared not about the structure of $F$ or $G$, Theorem \ref{thm:general} is correspondingly robust. The decomposition of $\G$ is not needed for item \ref{item:general1} and serves only to transfer the condition from almost every time to every time, and in particular to the initial time; it makes the trace of $\Pp\G\phi$ on $\bd$, which is defined for $\phi\in\Wtwo$, continuous in the norm of $\Wsig$. Moreover, nothing here is specific to two dimensions. In three dimensions, with the functional setting of Subsection \ref{subs:functional} unchanged, Theorem \ref{thm:general} holds with the same proof, using the inequality $\norm{B(f,f)}\leq c\norm{\nabla f}^{3/2}\norm{f}_{W^{2,2}}^{1/2}$ in place of \eqref{eq:nonlinear}. 
\end{remark}

\begin{remark}\label{rem:manyBM}
We have considered a single Brownian Motion for simplicity. Let $(W^i)_{i\geq1}$ be independent Brownian Motions and $(\G^i)_{i\geq1}$ operators satisfying Assumption \ref{ass:noise} with constants $c_i$ such that $\sum_ic_i^2<\infty$. The It\^{o} form is \eqref{eq:ito} with the terms $\frac12\sum_i\int_0^t(\Pp\G^i)^2u_s\,\dd s$ and $\sum_i\int_0^t\Pp\G^iu_s\,\dd W^i_s$. Proposition \ref{prop:key} extends to a noise $\sum_i\int_0^tG^i_s\,\dd W^i_s$, with $\norm{G_s}_{W^{1,2}}^2$ replaced by $\sum_i\norm{G^i_s}_{W^{1,2}}^2$ in \eqref{eq:key-reg}, and with the conclusion that every $G^i_s$ is zero on $\bd$ for almost every $s\in[0,\tau]$. The proof is unchanged, the martingale $m$ in that proof now being $\sum_i\int_0^{t\wedge\tau}\inner{\gamma G^i_s}{h}_{L^2(\bd)}\,\dd W^i_s$, whose quadratic variation is $\int_0^{t\wedge\tau}\sum_i\inner{\gamma G^i_s}{h}_{L^2(\bd)}^2\,\dd s$. If the operators $\G^i$ are of the form considered in Theorem \ref{thm:general}, then the solution must belong to the intersection $\bigcap_iK_i$ of the corresponding spaces. The contributions of the different Brownian Motions to the quadratic variation only add and cannot cancel: additional noise makes the constraint more severe.
\end{remark}

\subsection{Construction of Incompatible Initial Conditions}\label{subs:orderzero}

To illustrate Theorem \ref{thm:general}, and in preparation for Section \ref{sec:transport}, we study the multiplication operators
$$\G\phi:=M\phi,\qquad M\in W^{1,\infty}\left(\dom;\R^{2\times2}\right).$$
Such an operator is bounded on $L^2$ and from $W^{1,2}_0$ into itself, so Theorem \ref{thm:general} applies with $\G_0=\G$ and $\G_1=0$, and the space \eqref{eq:K} is
\begin{equation}\label{eq:KM}
K_M:=\left\{\phi\in\Wsig:\ \Pp(M\phi)\in\Wsig\right\}.
\end{equation}
Whilst $K_M$ was shown to be a closed subspace of $W^{1,2}_{\sigma}$ in Theorem \ref{thm:general}, in order to prove if and when it is a proper subspace we first establish the following characterisations.

\begin{lemma}\label{lem:pressure}
Let $M\in W^{1,\infty}(\dom;\R^{2\times2})$ and $\phi\in\Wsig$. There exists $q\in W^{2,2}(\dom;\R)$, unique up to an additive constant, such that $(I-\Pp)(M\phi)=\nabla q$, and the following hold.
\begin{enumerate}[label=\textup{(\roman*)}]
\item\label{item:p2} $\Pp(M\phi)=-\nabla q$ on $\bd$. Consequently $\phi\in K_M$ if and only if $\nabla q$ is zero on $\bd$, or equivalently if and only if $q$ is constant on $\bd$.
\item\label{item:p4} $\phi\in K_M$ if and only if $\int_{\dom}M\phi\cdot\nabla h\,\dd x=0$ for every $h\in C^2(\overline{\dom};\R)$ which is harmonic in $\dom$.
\end{enumerate}
\end{lemma}

\begin{proof}
As $M$ is Lipschitz and $\phi$ is zero on $\bd$, we have $M\phi\in W^{1,2}_0$. The existence of $q$ is then \eqref{eq:helmholtz}, and $\Pp(M\phi)=M\phi-\nabla q$ has the same trace as $-\nabla q$. This establishes the first part of \ref{item:p2}, and note that as $\Pp(M\phi) \in \Wbar$ then by \eqref{eq:Wsig} it belongs to $\Wsig$ if and only if it is zero on $\bd$, that is if and only if $\nabla q$ is zero on $\bd$. For part \ref{item:p2} it now only remains to show that this property is equivalent to $q$ being constant on $\partial \mathscr{O}$; since $\Pp(M\phi)\in\Wbar$ has zero normal component on $\bd$, we always have $\gamma(\nabla q)\cdot\nn=0$, that is $\partial_{\nn}q=0$ on $\bd$. Therefore $\nabla q$ is zero on $\bd$ if and only if $\gamma(\nabla q)\cdot\tg=0$, where $\tg$ is the unit tangent to $\bd$. Now $\gamma(\nabla q)\cdot\tg$ is the derivative of the trace of $q$ along $\bd$: this is the chain rule if $q$ is smooth on $\overline{\dom}$, and it follows for $q\in W^{2,2}(\dom;\R)$ by density and the trace inequality \eqref{eq:trace}. As $\bd$ is connected, this derivative is zero if and only if $q$ is constant on $\bd$.
\bl
For \ref{item:p4}, let $h\in C^2(\overline{\dom};\R)$ be harmonic in $\dom$. As $\Pp(M\phi)\in\Lsig$ is orthogonal to the gradient $\nabla h$, then $\int_{\dom}M\phi\cdot\nabla h\,\dd x=\int_{\dom}\nabla q\cdot\nabla h\,\dd x$ and by Green's Identity with $\Delta h=0$ this gives
\begin{equation}\label{eq:green}
\int_{\dom}M\phi\cdot\nabla h\,\dd x=\int_{\bd}q\,\partial_{\nn}h\,\dd S .
\end{equation}
Now let $\phi\in K_M$, so that by \ref{item:p2} $q$ is equal to a constant on $\bd$. By the Divergence Theorem $\int_{\bd}\partial_{\nn}h\,\dd S=\int_{\dom}\Delta h\,\dd x=0$, so that the right-hand side of \eqref{eq:green} is $q\int_{\bd}\partial_{\nn}h\,\dd S=0$. Conversely, suppose that the left-hand side of \eqref{eq:green} is zero for every $h\in C^2(\overline{\dom};\R)$ which is harmonic in $\dom$. By assumption and \eqref{eq:green} we have that $\int_{\bd}q\,\partial_{\nn}h\,\dd S = 0$, however we wish to extend this to $\int_{\bd}qg\,\dd S = 0$ for every smooth $g$ on $\partial \mathscr{O}$ with $\int_{\bd}g\,\dd S = 0$. If we succeed, we may deduce that $q$ is constant on $\bd$ and conclude the proof. For every such $g$ the Neumann problem $\Delta h = 0$ in $\mathscr{O}$, $\partial_{\nn}h=g$ on $\bd$ has a solution which is smooth up to the boundary, so $g$ can be realised as $\partial_{\nn}h$ on $\bd$ hence $q$ is constant on $\bd$ and $\phi \in K_M$ by part \ref{item:p2}.
\end{proof}

Lemma \ref{lem:pressure} sets up a test that one may use to check if $\phi \in K_M$, which is local on the support of $\phi$ and thus significantly easier to work with. We exploit this test in relation to the \emph{trace-free symmetric part} of $M$,
$$\Mo:=\frac12\left(M+M^{\T}\right)-\frac12\tr(M)I=\frac12\begin{pmatrix}M_{11}-M_{22}&M_{12}+M_{21}\\[2pt]M_{12}+M_{21}&M_{22}-M_{11}\end{pmatrix}.$$
We shall also use $B_r(x_0)$ to denote the open ball of radius $r$ centred at $x_0$.

\begin{proposition}\label{prop:Ksmall}
Let $M\in W^{1,\infty}(\dom;\R^{2\times2})$ and suppose that $\Mo(x_0)\neq0$ for some $x_0\in\dom$. Then there exists an $r>0$ such that $\nabla^{\perp}\psi\in C^{\infty}_{0,\sigma}\setminus K_M$ for every non-negative $\psi\in C^{\infty}_0(B_r(x_0);\R)$ which is not identically zero. In particular $K_M$ is a closed proper linear subspace of $\Wsig$, its complement $\Wsig\setminus K_M$ is open and dense in $\Wsig$, and $C^{\infty}_{0,\sigma}\setminus K_M$ is dense in $\Wsig$.
\end{proposition}

\begin{proof}
Considering the different parts of $\Mo(x_0)$, define $m_s:=\frac12(M_{12}+M_{21})(x_0)$ and $m_d:=\frac12(M_{11}-M_{22})(x_0)$ so that $\Mo(x_0)$ has diagonal entries $m_d,-m_d$ and off-diagonal entries $m_s$. In particular, $m_s^2+m_d^2=\frac12|\Mo(x_0)|^2>0$. With $y:=x-x_0$, consider the quadratic polynomial
$$h(x):=m_s\left(y_1^2-y_2^2\right)-2m_d\,y_1y_2 .$$
It is harmonic, with $\partial_1^2h=2m_s=-\partial_2^2h$. Lemma \ref{lem:pressure} \ref{item:p4} ensures that $\int_{\dom}M\phi\cdot\nabla h\,\dd x=0$ for every $\phi\in K_M$; we therefore aim to construct a $\phi \in W^{1,2}_{\sigma}$ for which this integral is non-zero, which will be done via stream functions. For $\psi\in C^{\infty}_0(\dom;\R)$, an integration by parts gives
\begin{equation}\label{eq:ell-curl}
\int_{\dom}M\nabla^{\perp}\psi\cdot\nabla h\,\dd x=\int_{\dom}\nabla^{\perp}\psi\cdot M^{\T}\nabla h\,\dd x=-\int_{\dom}\psi\,\curl\left(M^{\T}\nabla h\right)\dd x .
\end{equation}
Expanding the derivatives and using $\partial_2^2h=-\partial_1^2h$, we find
\begin{align*}
\curl\left(M^{\T}\nabla h\right)&=\partial_1\big(M_{12}\,\partial_1h+M_{22}\,\partial_2h\big)-\partial_2\big(M_{11}\,\partial_1h+M_{21}\,\partial_2h\big)\\
&=(M_{12}+M_{21})\,\partial_1^2h+(M_{22}-M_{11})\,\partial_1\partial_2h\\
&\quad+(\partial_1M_{12}-\partial_2M_{11})\,\partial_1h+(\partial_1M_{22}-\partial_2M_{21})\,\partial_2h.
\end{align*}
 Let us first investigate the second order terms. As $M$ is Lipschitz, $(M_{12}+M_{21})(x)=2m_s+O(|y|)$ and $(M_{22}-M_{11})(x)=-2m_d+O(|y|)$. Recalling that $\partial_1^2h = 2m_s$, and observing that $\partial_1\partial_2h=-2m_d$, the terms of second order contribute $4(m_s^2+m_d^2)$ up to an error $O(|y|)$ with factor dependent on the Lipschitz constant of $M$, $m_s$ and $m_d$. The terms of first order in $h$ are themselves of order $|y|$, as the first derivatives of $M$ are bounded and $|\nabla h(x)|\leq c|y|$ given $\nabla h$ is Lipschitz and centred at $x_0$. Hence
\begin{equation}\label{eq:leading}
\curl\left(M^{\T}\nabla h\right)=4\left(m_s^2+m_d^2\right)+E,
\end{equation}
where $|E(x)|\leq C|y|$ for almost every $x\in\dom$. The idea now is to construct a positive $\psi$ with support localised around $x_0$, so that the error term is small and the quantity in \eqref{eq:leading} must be positive on the support of $\psi$. Indeed, choose $r>0$ such that $B_r(x_0)\subset\dom$ and $Cr\leq2(m_s^2+m_d^2)$: this implies that $\curl(M^{\T}\nabla h)\geq2(m_s^2+m_d^2)$ almost everywhere on $B_r(x_0)$. For a non-negative $\psi\in C^{\infty}_0(B_r(x_0);\R)$ which is not identically zero, \eqref{eq:ell-curl} gives $\int_{\dom}M\nabla^{\perp}\psi\cdot\nabla h\,\dd x\leq-2(m_s^2+m_d^2)\int_{\dom}\psi\,\dd x<0$, and so $\nabla^{\perp}\psi\notin K_M$ by Lemma \ref{lem:pressure} \ref{item:p4}.
\bl
In particular, $K_M$ is a proper subset of $\Wsig$ which is a closed linear subspace by Theorem \ref{thm:general}. Its complement is therefore open and dense in $\Wsig$. As $C^{\infty}_{0,\sigma}$ is dense in $W^{1,2}_{\sigma}$, its intersection with the open and dense set $\Wsig\setminus K_M$ is again dense, and this is $C^{\infty}_{0,\sigma}\setminus K_M$. 
\end{proof}

Proposition \ref{prop:Ksmall} does not cover the case in which $\Mo$ vanishes identically, that is $M=aI+bJ$ for scalar functions $a,b$. This is treated in the result below, as well as an example where $K_M$ is in fact the whole of $W^{1,2}_{\sigma}$.

\begin{proposition}\label{prop:dichotomy}
Let $M=aI+bJ$ with $a,b\in W^{2,\infty}(\dom;\R)$.
\begin{enumerate}[label=\textup{(\roman*)}]
\item\label{item:d1} If $\nabla^{\perp}a-\nabla b$ is not identically zero, then the conclusions of Proposition \ref{prop:Ksmall} hold at every point $x_0\in\dom$ at which it is non-zero. In particular, for a scalar function $m\in W^{2,\infty}(\dom;\R)$ which is not constant, the space $K_{mI}$ associated with the noise $\G\phi=m\phi$ is a proper subspace of $\Wsig$.
\item\label{item:d2} If $\nabla^{\perp}a=\nabla b$, that is if $a+ib$ is a holomorphic function of $z=x_1+ix_2$, then $K_M=\Wsig$.
\end{enumerate}
\end{proposition}

\begin{proof}
Referring to \eqref{eq:ell-curl}, we have $M^{\T}\nabla h=a\nabla h-b\nabla^{\perp}h$ and furthermore
\begin{align*}
\curl\left(M^{\T}\nabla h\right)&=\partial_1\big(-b\,\partial_1h+a\,\partial_2h\big)-\partial_2\big(a\,\partial_1h+b\,\partial_2h\big)\\
&=a\left(\partial_1\partial_2h-\partial_2\partial_1h\right)-b\left(\partial_1^2h+\partial_2^2h\right) +\left(\partial_1a\,\partial_2h-\partial_2a\,\partial_1h\right)-\left(\partial_1b\,\partial_1h+\partial_2b\,\partial_2h\right)\\
&=-b\,\Delta h+\left(\nabla^{\perp}a-\nabla b\right)\cdot\nabla h\\
&=\left(\nabla^{\perp}a-\nabla b\right)\cdot\nabla h
\end{align*}
using in the last line that $h$ is harmonic. Let us set $v:=\nabla^{\perp}a-\nabla b\in W^{1,\infty}(\dom;\R^2)$, so that $\curl(M^{\T}\nabla h)=v\cdot\nabla h$. For \ref{item:d1}, let $x_0$ be any point such that $v(x_0)\neq0$. Consider the linear function $h(x):=v(x_0)\cdot(x-x_0)$, which is harmonic with $\nabla h=v(x_0)$. As $v$ is Lipschitz,
$$\curl\left(M^{\T}\nabla h\right)=v\cdot v(x_0)=|v(x_0)|^2+E,\qquad|E(x)|\leq C|x-x_0| .$$
This is \eqref{eq:leading} with $|v(x_0)|^2$ in place of $4(m_s^2+m_d^2) = 2|\Mo (x_0)|^2$, and the proof of Proposition \ref{prop:Ksmall} applies verbatim with this function $h$. For $M=mI$ we have $v=\nabla^{\perp}m$, which is not identically zero unless $m$ is constant.
\bl
As for \ref{item:d2}, let $\phi\in\Wsig$ and $\psi\in W^{2,2}(\dom;\R)\cap W^{1,2}_0(\dom;\R)$ be a stream function such that $\phi=\nabla^{\perp}\psi$. Using $J\nabla\psi=\nabla^{\perp}\psi$ and $J\nabla^{\perp}\psi=-\nabla\psi$, as well as the assumption that $\nabla^{\perp}a=\nabla b$,
$$M\phi=a\nabla^{\perp}\psi-b\nabla\psi=\nabla^{\perp}(a\psi)-\nabla(b\psi)+\psi\left(\nabla b-\nabla^{\perp}a\right)=\nabla^{\perp}(a\psi)-\nabla(b\psi) .$$
Now $a\psi\in W^{1,2}_0(\dom;\R)$, so $\nabla^{\perp}(a\psi) \in \Lsig$. Therefore $\Pp(M\phi) = \nabla^{\perp}(a\psi)$ and $(I-\Pp)(M\phi)=-\nabla(b\psi)$, so the function $q=-b\psi$ of Lemma \ref{lem:pressure} is zero on $\bd$. By Lemma \ref{lem:pressure} \ref{item:p2}, $\phi\in K_M$.
\end{proof}

Propositions \ref{prop:Ksmall} and \ref{prop:dichotomy} give a complete picture for $M\in W^{2,\infty}(\dom;\R^{2\times2})$. Indeed, as soon as $\Mo \neq 0$ then Proposition \ref{prop:Ksmall} applies and $K_M$ is a proper subspace. If $\Mo = 0$ then  $M=aI+bJ$ and there are two cases, namely that $a+ib$ is holomorphic or it is not; these cases determine whether or not $K_M$ is a proper subspace of $W^{1,2}_{\sigma}$. We should note that $M = mI$ for a constant $m$ is a trivial case as $m\phi$ is clearly in $W^{1,2}_{\sigma}$ whenever $\phi$ is, and this example falls in the holomorphic setting as $\nabla^{\perp}m = 0$.

\section{Transport and Transport--Stretching Noise}\label{sec:transport}

This section is dedicated to the proof of the main theorem, Theorem \ref{thm:intro-transport}. The strategy, of course, is to apply Theorem \ref{thm:general} and Proposition \ref{prop:Ksmall}. Subsection \ref{subs:structure} exposes the structure of the noise in order to fit the assumptions of these results, and Subsection \ref{subs:nonexistence} states the main theorem more precisely and wraps up the proof. Throughout this section $\xi\in W^{2,\infty}\left(\dom;\R^2\right) \cap W^{1,2}_{\sigma}$ as in Theorem \ref{thm:intro-transport}.

\subsection{The Structure of the Noise}\label{subs:structure}

The following lemma will validate the applications of Theorem \ref{thm:general} and Proposition \ref{prop:Ksmall}. For this, we define the deformation tensor
$$D\xi = \frac{1}{2}\left(\nabla \xi + (\nabla \xi)^{\T} \right)$$
and note that both $\nabla \xi$ and $D\xi$ belong to $W^{1,\infty}(\mathscr{O};\R^{2 \times 2})$.
To make the different cases of \eqref{eq:noises} clear, in this subsection alone we shall use the symbols of $\G$ to denote the transport operator and $\mathscr{G}$ the transport--stretching operator, and likewise for the operators and spaces associated with them.

\begin{lemma}\label{lem:structure}
Let
$$\G u:=(\xi\cdot\nabla)u\qquad\text{and}\qquad\mathscr{G}u:=(\xi\cdot\nabla)u+(\nabla\xi)^{\T}u$$
be the two operators in \eqref{eq:noises}, and for $u\in W^{1,2}$ let $[\xi,u]:=(\xi\cdot\nabla)u-(u\cdot\nabla)\xi$.
\begin{enumerate}[label=\textup{(\roman*)}]
\item\label{item:s1} The decompositions $\G=\G_0+\G_1$ and $\mathscr{G}=\mathscr{G}_0+\mathscr{G}_1$ with
$$\G_0u:=(\nabla\xi)u,\qquad\G_1u:=[\xi,u],\qquad\mathscr{G}_0u:=2(D\xi)u,\qquad\mathscr{G}_1u:=[\xi,u] $$
satisfy the conditions of Theorem \ref{thm:general}.
\item\label{item:s3} The spaces \eqref{eq:K} associated with $\G$ and with $\mathscr{G}$ are, in the notation \eqref{eq:KM},
\begin{align*}
K&:=\left\{\phi\in\Wsig:\ \Pp\G_0\phi\in\Wsig\right\}=\left\{\phi\in\Wsig:\ \Pp\big((\nabla\xi)\phi\big)\in\Wsig\right\}=K_{\nabla\xi},\\
\mathscr{K}&:=\left\{\phi\in\Wsig:\ \Pp\mathscr{G}_0\phi\in\Wsig\right\}=\left\{\phi\in\Wsig:\ \Pp\big((D\xi)\phi\big)\in\Wsig\right\}=K_{D\xi}.
\end{align*}
\item\label{item:s4} The matrix fields $\nabla\xi$ and $D\xi$ have the same trace-free symmetric part, namely $D\xi$. If $\xi$ is not identically zero then neither is $D\xi$.
\end{enumerate}
\end{lemma}

\begin{proof}
We shall prove each item in turn.
\bl
\ref{item:s1} Since $(u\cdot\nabla)\xi=(\nabla\xi)u$, we have $(\xi\cdot\nabla)u=[\xi,u]+(\nabla\xi)u$, and adding $(\nabla\xi)^{\T}u$ to both sides gives $(\xi\cdot\nabla)u+(\nabla\xi)^{\T}u=[\xi,u]+\big(\nabla\xi+(\nabla\xi)^{\T}\big)u=[\xi,u]+2(D\xi)u$. The properties of $\G_0$ and $\mathscr{G}_0$ are immediate, given that the matrices $\nabla \xi$ and $D\xi$ belong to $W^{1,\infty}(\mathscr{O};\R^{2 \times 2})$. The boundedness properties of $\mathcal{G}_1 = \mathscr{G}_1$ are similarly clear, so it only remains to show that if $u \in W^{2,2}_{\sigma}$ then $[\xi,u] \in W^{1,2}_{\sigma}$. This involves verifying that the field is divergence-free and zero on $\partial \mathscr{O}$: firstly, we have that
\begin{align*}
\Div[\xi,u]&=\sum_{j,k}\partial_j\left(\xi^k\,\partial_ku^j-u^k\,\partial_k\xi^j\right)\\
&=\sum_{j,k}\left(\partial_j\xi^k\,\partial_ku^j-\partial_ju^k\,\partial_k\xi^j\right)+(\xi\cdot\nabla)\Div u-(u\cdot\nabla)\Div\xi\\
&=0
\end{align*}
having used the divergence-free properties of both $u$ and $\xi$ and interchanged the order of summation. Secondly, $(\nabla\xi)u \in W^{1,2}_0$ using again that $\nabla \xi \in W^{1,\infty}(\mathscr{O};\R^{2 \times 2})$ and $u \in W^{1,2}_0$, whilst $(\xi\cdot\nabla)u \in W^{1,2}_0$ can be similarly observed by using both that $\xi \in W^{1,2}_0$ and $\xi \in W^{1,\infty}(\mathscr{O};\R^{2})$, through smooth approximations of $\nabla u \in W^{1,2}(\mathscr{O};\R^{2 \times 2})$.

\bl
\ref{item:s3} This is an immediate consequence of part \ref{item:s1}, ignoring the superfluous $2$ in $\mathscr{G}_0$.
\bl
\ref{item:s4} We recall the definition of the trace-free symmetric part,
$$\Mo:=\frac12\left(M+M^{\T}\right)-\frac12\tr(M)I.$$
As $\tr(\nabla\xi)=\Div\xi=0$, then
$$(\nabla \xi)^{\circ} = \frac{1}{2}\left(\nabla \xi + (\nabla \xi)^{\T} \right) = D\xi.$$
Similarly $\tr(D\xi) = \Div\xi=0$, and as $D\xi$ is also already symmetric, $(D\xi)^{\circ}$ is simply itself. To prove that this is not identically zero whenever $\xi$ is non-zero, observe that $$|D\xi|^2=\frac14\sum_{j,k}\left(\partial_k\xi^j+\partial_j\xi^k\right)^2=\frac12|\nabla\xi|^2+\frac12\sum_{j,k}\partial_k\xi^j\,\partial_j\xi^k$$
and as $\xi$ is zero on $\bd$ and divergence-free, an integration by parts gives
$$\sum_{j,k}\int_{\dom}\partial_k\xi^j\,\partial_j\xi^k\,\dd x=-\int_{\dom}(\xi\cdot\nabla)\Div\xi\,\dd x=0.$$
Therefore $2\norm{D\xi}^2=\norm{\nabla\xi}^2$, and if $\xi$ is not identically zero, then given that it is zero on $\partial \mathscr{O}$ we must have that $\norm{\nabla\xi} > 0$. In particular, $\norm{D\xi} > 0$ so $D\xi$ is not identically zero.
\end{proof}

    We recall the heuristic of this work, that it is the pressure generated by the noise which transmits noise to the boundary instantaneously and causes a loss of regularity. This pressure is $(I - \Pp)\mathcal{G}u$, which Lemma \ref{lem:structure} shows is equal to $(I - \Pp)\mathcal{G}_0u$, and similarly for $\mathscr{G}$ of the lemma. The fact that the boundary contribution of the pressure generated by the noise comes only from a zero order part is central to our proof, as in Theorem \ref{thm:general}.

\bl
We also note that the transport--stretching operator maps gradients to gradients, $\mathscr{G}\nabla g=\nabla(\xi\cdot\nabla g)$, so that $\Pp\mathscr{G}\Pp=\Pp\mathscr{G}$ on $W^{1,2}$ and the It\^{o}--Stratonovich corrector in \eqref{eq:ito} is $\frac12(\Pp\mathscr{G})^2u=\frac12\Pp\mathscr{G}^2u$. This is the form of the equation written in \cite{Goo25jde}. The transport operator does not have this property, and the corrector $\frac12(\Pp\G)^2 u$ cannot be simplified.

\subsection{Non-Existence of Local Strong Solutions}\label{subs:nonexistence}

We can now state and prove the main result of this section, of which Theorem \ref{thm:intro-transport} is a special case. Here we return to the convention of the introduction, in which $\G$ stands for either of the operators in \eqref{eq:noises} and $K$ for the corresponding space \eqref{eq:K-xi-intro}.

\begin{theorem}\label{thm:transport}
Let $\G$ be either of the operators in \eqref{eq:noises}, and let $K$ be the corresponding space of Lemma \ref{lem:structure} \ref{item:s3}, that is
$$K=K_{\nabla\xi}\quad\text{if }\ \G=(\xi\cdot\nabla),\qquad K=K_{D\xi}\quad\text{if }\ \G=(\xi\cdot\nabla)+(\nabla\xi)^{\T}.$$
Let $u_0:\Omega\to\Wsig$ be $\F_0$-measurable and $u$ be a strong solution of the equation \eqref{eq:ito} up to a stopping time $\tau$. Then the following hold.
\begin{enumerate}[label=\textup{(\roman*)}]
\item\label{item:t1} $\PP$-a.s.\ on the event $\{\tau>0\}$, $u_t\in K$ for every finite $t\in[0,\tau]$. In particular
$$\PP\left(\{\tau>0\}\cap\{u_0\notin K\}\right)=0 .$$
\item\label{item:t2} If $\PP(u_0\notin K)>0$ then there does not exist a local strong solution of the equation \eqref{eq:ito} with initial condition $u_0$. If $\PP(u_0\notin K)=1$, in particular if $u_0$ is deterministic and does not belong to $K$, then $\tau=0$ $\PP$-a.s.: there is no stopping time, positive with positive probability, up to which a strong solution exists.
\item\label{item:t3} If $\xi$ is not identically zero then $K$ is a closed proper linear subspace of $\Wsig$. Its complement $\Wsig\setminus K$ is open and dense in $\Wsig$, and $C^{\infty}_{0,\sigma}\setminus K$ is dense in $\Wsig$. More precisely, let $x_0\in\dom$ be any point with $D\xi(x_0)\neq0$. Then there exists $r>0$ such that
$$\nabla^{\perp}\psi\in C^{\infty}_{0,\sigma}\setminus K$$
for every non-negative $\psi\in C^{\infty}_0(B_r(x_0);\R)$ which is not identically zero.
\end{enumerate}
\end{theorem}

\begin{proof}
By Lemma \ref{lem:structure}, $\G$ is of the form considered in Theorem \ref{thm:general} and the space \eqref{eq:K} of that theorem is $K$. Item \ref{item:t1} is therefore Theorem \ref{thm:general} \ref{item:general2}, and \ref{item:t2} is an immediate consequence of \ref{item:t1}. Item \ref{item:t3} is similarly apparent by applying Proposition \ref{prop:Ksmall}, justified by Lemma \ref{lem:structure} \ref{item:s4}.
\end{proof}

\begin{remark}\label{rem:small}
We make no statement on the existence of solutions when $u_0 \in K$. The constraint is one on the dynamics and not only on the initial condition: by Theorem \ref{thm:transport} \ref{item:t1} a strong solution must remain in $K$, and so the set of initial conditions from which a local strong solution exists is a subset of $K$ which may well be much smaller.
\end{remark}

\begin{remark}\label{rem:3Dtransport}
For a family $(\xi_i)_{i\geq1}$ in $W^{2,\infty}(\dom;\R^2)\cap\Wsig$ with $\sum_i\norm{\xi_i}_{W^{2,\infty}}^2<\infty$, and the noise $\sum_i\G^iu\circ\dd W^i$ driven by independent Brownian Motions, Remark \ref{rem:manyBM} shows that a strong solution must remain in $\bigcap_iK_i$ where $K_i$ is the space of Theorem \ref{thm:transport} associated with $\xi_i$. Theorem \ref{thm:transport} therefore holds with this intersection in place of $K$, and it is a proper subspace as soon as one of the $\xi_i$ is not identically zero.
\end{remark}

Theorem \ref{thm:transport} explicitly constructs a deterministic initial condition from which no local strong solution exists, namely $u_0 = \nabla^{\perp}\psi$ as in item \ref{item:t3}. For random initial conditions, there are far simpler examples.

\begin{theorem}\label{thm:gaussian}
Let $\G$ be either of the operators in \eqref{eq:noises} and suppose that $\xi$ is not identically zero. Let $u_0:\Omega\to\Wsig$ be $\F_0$-measurable with non-degenerate Gaussian law, in the sense that $\ell(u_0)$ has positive variance for every non-zero continuous linear functional $\ell$ on $\Wsig$. If $u$ is a strong solution of the equation \eqref{eq:ito} up to a stopping time $\tau$, then $\tau=0$ $\PP$-a.s. In particular, there does not exist a local strong solution of the equation \eqref{eq:ito} with initial condition $u_0$.
\end{theorem}

\begin{proof}
Let $K$ be as in Theorem \ref{thm:transport}, which by the proof of Theorem \ref{thm:general} is the kernel of the bounded linear operator $\mathcal{T}:\phi\mapsto\gamma\,\Pp(M\phi)$ from $\Wsig$ into $L^2(\bd;\R^2)$. By Theorem \ref{thm:transport} \ref{item:t3} there exists $\phi_0\in\Wsig\setminus K$, and we define
$$\ell(\phi):=\inner{\mathcal{T}\phi}{\mathcal{T}\phi_0}_{L^2(\bd)}.$$
This is a continuous linear functional on $\Wsig$ which is zero on $K$ but non-zero globally as $\ell(\phi_0)=\norm{\mathcal{T}\phi_0}_{L^2(\bd)}^2>0$. As $\ell(u_0)$ is a real valued Gaussian random variable with positive variance,
$$\PP(u_0\in K)\leq\PP(\ell(u_0)=0)=0 .$$
Therefore $\PP(u_0\notin K)=1$ and the result is Theorem \ref{thm:transport} \ref{item:t2}.
\end{proof}

\textbf{AI Disclosure Statement:} This work represents the author's first foray into AI in research, namely a `collaboration' with Claude's Fable 5.1 (and later to a lesser extent, Fable 5.2) to arrive at many of the manuscript's key ideas. Those ideas have been significantly refined, and the exposition of those ideas, including the writing of all proofs, was done by the author (though often through rewriting Claude generated text which was produced under precise instruction and numerous iterations). Of course, the author has fully verified the article's content and is accountable for it. Claude was further used to review the manuscript and to survey the literature, the results of which were incorporated by the author via a similar `collaborative' workflow.

\phantomsection

\end{document}